\documentclass[11pt,a4paper,reqno]{amsart}
\usepackage{amsmath,amssymb,booktabs}
\usepackage[margin=27mm,top=25mm,bottom=26mm,headheight=14pt,headsep=6mm]{geometry}
\usepackage[hidelinks]{hyperref}
\hypersetup{pdftitle={Rational area and coefficient denominators in the perfect triangle problem},pdfauthor={Qizhen Wang},
 pdfsubject={Number theory (author version 2)},pdfkeywords={Perfect triangles, rational medians, descent, sieve methods}}
\allowdisplaybreaks[2]
\newcommand{\Q}{\mathbb{Q}}
\newcommand{\Z}{\mathbb{Z}}
\newcommand{\F}{\mathbb{F}}
\newcommand{\OO}{\mathcal{O}}
\DeclareMathOperator{\sfree}{sf}
\newtheorem{theorem}{Theorem}
\newtheorem{lemma}[theorem]{Lemma}
\newtheorem{proposition}[theorem]{Proposition}
\theoremstyle{remark}
\newtheorem{remark}[theorem]{Remark}
\newcommand{\HH}{\mathcal H}
\newcommand{\htq}{\operatorname{ht}}
\newcommand{\odd}{\operatorname{odd}}

\title[Rational area and coefficient denominators]{Rational area and coefficient denominators\\ in the
perfect triangle problem}
\author{Qizhen Wang}
\address{Department of Pure and Applied Mathematics, Graduate School of Fundamental Science and Engineering, Waseda University, 3-4-1 Okubo, Shinjuku-ku, Tokyo 169-8555, Japan}
\email{a1033291521@akane.waseda.jp}
\date{}
\begin{document}
\begin{abstract}
In the signed Buchholz parametrization of triangles with two rational medians, we ask when
fixing one parameter excludes nondegenerate rational-area triangles for all rational values of the other.
We call such a section empty and order the sections by the primitive middle coefficient $D$
of Buchholz's linear relation. The rational parameters giving empty sections and those giving nonempty sections are both dense in $\mathbb{R}$.
For every nonempty open interval $I$ and all sufficiently large $Y$, at least
$c_I Y/(\log Y)^8$ distinct integers in $(Y,2Y]$ occur as coefficient denominators of empty sections in $I$.
We combine uniform two-descent, linear forms in primes and a sieve for repeated norms.
A computer-assisted descent shows that exactly $968$ of the $1\,008$ coordinate lines with
$1<D\le400$ are empty. An orbit argument then gives $D\ge401$ in both coordinates for
every perfect triangle. On each nondegenerate rational section, infinitely many parameter
values give three rational medians and pass any prescribed finite set of local area tests.
\end{abstract}
\maketitle

\section{Introduction}\label{intro}

A perfect triangle has integral sides, integral medians and integral area. For the existence question we
may work with rational data, since a common dilation clears all denominators. We call two such triangles
of the same shape if they are similar, allowing a permutation of the sides. A primitive representative
has relatively prime integral sides. We use the term \emph{perfect shape} when some dilation is perfect.

Buchholz studied the area equation on fixed sections and along $\phi=\pm\theta$
\cite[Sections~4.7--4.8, pp.~65--74]{Thesis}. Buchholz and Rathbun constructed infinitely many Heron
triangles with two rational medians
\cite{BR97,BR98}. Hone \cite{Hone} studied the associated elliptic curve and its relation to Somos
sequences. For the obstruction to a third rational median on the classical curve $\mathcal C_4$, see
Buchholz and Stingley \cite{BS} and Ismail \cite{Ismail}. Buchholz \cite{Buchholz} and Dujella and Peral
\cite{DP} studied the elliptic curve for the third median. In the signed parameter plane, the real
inequalities and $2$-adic obstructions of \cite{Wang} restrict individual parameter pairs. We ask when a
single coordinate rules out \emph{every} rational value of the other coordinate.

\subsection*{Sections and denominators}

Write $t=\theta$, $f=\phi$. We use Buchholz's parametrization
\cite[p.~41, eq.~(3.14), and p.~42, Theorem~12]{Thesis} with the signed convention of \cite{Wang}.
We set the overall scale in Buchholz's theorem to one.
\begin{equation}\label{sides}
\begin{aligned}
a&=-2ft^2+(-f^2+2f+1)t+1-f^2, \\
b&=(f-1)t^2+2(f^2+f)t+1-f, \\
c&=(f+1)t^2+(-f^2+2f+1)t+f^2-f.
\end{aligned}
\end{equation}

Set
\[
 H=(a+b+c)(-a+b+c)(a-b+c)(a+b-c),\qquad Q_t(f)=2a^2+2b^2-c^2.
\]
The condition $H>0$ is equivalent to the strict triangle inequalities for $|a|,|b|,|c|$, and the area is
then $\sqrt H/4$. The medians to $|a|,|b|$ are rational by the two relations in Section~\ref{orbits}.
The square $Q_t(f)$ of the remaining doubled median expands to the right-hand side of
\cite[p.~43, eq.~(3.15)]{Thesis}. Write $\Q^{\times2}$ for the nonzero rational squares.
Define
\[
 N(t)=\#\{f\in\Q:H(t,f)\in\Q^{\times2}\},\qquad
 \mathcal A=\{t\in\Q:N(t)>0\}.
\]
We call $t$ an \emph{empty section} if $N(t)=0$. We impose no height restriction on $f$. We distinguish
emptiness from the weaker assertion that no point on the section represents a perfect shape.

Buchholz's derivation gives a linear relation among the sides whose coefficients depend only
on $t$ \cite[pp.~40--41, eqs.~(3.11)--(3.13)]{Thesis}. Write it in primitive integral form as
$Ua+Db+Vc=0$ with $D>0$. For $t=A/B$ in lowest terms, $B>0$, we have
\begin{equation}\label{defD}
 D(t)=\frac{A^2+B^2}{g},\qquad
 g=\begin{cases}2& A,B\text{ both odd},\\1&\text{otherwise}.\end{cases}
\end{equation}
The pair $(U/D,V/D)$ lies on the circle $u^2+v^2=2$. Its signed permutations give an orbit
$\OO(t)$ of eight parameters when $D>1$. We use the common value of $D$ to order these
orbits. If one section in an orbit is empty, Lemma~\ref{propagation}
excludes the entire orbit for perfect shapes. For example, $t=1/3$ yields a rational-area triangle
with sides $73,51,26$, yet its orbit contains the empty section $t=2$.

\subsection*{Earlier searches}
The search program in \cite[Appendix~A, pp.~99--101]{Thesis} generates coprime pairs
$1\le p<q\le400$ and computes $p^2+q^2$ for each parameter. The outer loop runs over
the sum of two list indices. The routine on pp.~102--103 tests the area.
B\'acskai et al.\ \cite[Section~6]{BBSR} use bounds on the
naive heights of both parameters. In Theorem~\ref{bound} the cutoff $400$ applies to the
primitive coefficient $D$ of one parameter. Our descent treats all rational values of
the other parameter on each section certified empty.
\subsection*{Main results}

\begin{theorem}\label{bound}
Every parameter pair representing a perfect shape satisfies $D(t),D(f)\ge401$. Among the $1\,008$
vertical and horizontal lines with $1<D\le400$, exactly $968$ have no nondegenerate rational-area point.
The corresponding counts for $1<D\le100$ are $256$ and $240$.
\end{theorem}

Our second result concerns arbitrarily large coefficient denominators. The same integer can occur in
different orbits, so counting distinct denominators requires controlling coincidences of two sums of
squares.

\begin{theorem}\label{main}
Both $\mathcal A$ and $\Q\setminus\mathcal A$ are dense in $\mathbb R$. For every nonempty open interval
$I\subset\mathbb R$ and all sufficiently large $Y$,
\begin{equation}\label{dyadic}
 \#\{d\in\Z:Y<d\le 2Y,\ \exists t\in I\cap\Q,\ D(t)=d,\ N(t)=0\}
 \gg_I \frac{Y}{(\log Y)^8}.
\end{equation}
The same lower bound holds for distinct empty sections in this range and for distinct orbits containing
such a section. All these conclusions hold with the two coordinates interchanged.
\end{theorem}

For each $d$ counted in \eqref{dyadic}, at least one orbit of denominator $d$ is excluded for perfect
shapes. Other orbits at the same $d$ need not have been tested. Theorem~\ref{bound} treats every orbit
in its finite range. Neither result imposes an upper limit on $D$ for a possible perfect shape.

The proof of Theorem~\ref{bound} first restricts the rational square classes of eight linear factors. A
nondegenerate solution in any surviving class would give a point with nonzero ordinate on a suitable
elliptic curve. We prove that every rational point of that curve has order dividing two.
Sections~\ref{families} and \ref{descent} make the same calculation uniform as eight primes vary.
Section~\ref{norms} uses a sieve on pairs of representations of the same integer to prove
\eqref{dyadic}. In particular the logarithmic exponent for distinct denominators is the same as for the
prime construction itself.

Theorem~\ref{locals} shows a limitation of local tests. Even after imposing the third median globally,
finitely many local area tests leave infinitely many rational points on each nondegenerate section.
The appendices treat reciprocal parameters, which do not satisfy the prime conditions of our
construction. Section~\ref{certs} describes the programs that reproduce the finite calculations.

\section{Coefficient orbits and changes of signs}\label{orbits}

\subsection*{Buchholz's relation}
Buchholz gives $ua+vb=wc$ as the second relation in
\cite[Section~3.6, p.~41, eq.~(3.13)]{Thesis}.
We follow the notation of \cite[Section~2]{Buchholz} and the signed convention of
\cite{Wang}. To distinguish the integral coefficients from coordinates on the circle, we
write the relation and its norm identity as
\[
 r_2a+s_2b=t_2c,\qquad r_2^2+t_2^2=2s_2^2.
\]
For $(p_2,q_2)=(A,B)$ the unnormalized coefficients are
\[
 r_2=2AB+A^2-B^2,\qquad s_2=A^2+B^2,\qquad t_2=2AB-A^2+B^2.
\]
Thus $D$ is the primitive middle coefficient of this relation. Explicitly,
\[
 (U,D,V)=\frac{(r_2,s_2,-t_2)}{\gcd(r_2,s_2,t_2)} .
\]

Set $\lambda(t)=t^2+2t-1$, $\mu(t)=t^2+1$, $\nu(t)=t^2-2t-1$, and write
\[
 R(t)=(\lambda,\mu,\nu)(t),\qquad S(f)=(\mu,\nu,\lambda)(f).
\]
In the notation above, $B^2R(t)=(r_2,s_2,-t_2)$. Likewise, for reduced $f=m/n$,
the first relation $r_1c+s_1a=t_1b$ gives $n^2S(f)=(s_1,-t_1,r_1)$, so the corresponding
primitive coefficient of $a$ is $D(f)$. Expansion gives $R(t)\times S(f)=-2(a,b,c)$.

The equations $R(t)\cdot(a,b,c)=S(f)\cdot(a,b,c)=0$ are quadratic in their respective parameters. On any
nondegenerate signed triple of rational sides the roots are given by Buchholz's inverse
formulas \cite[p.~48, derivation of (3.16)]{Thesis},
\begin{equation}\label{inverse}
 t=\frac{c-a\pm\sqrt{2a^2+2c^2-b^2}}{a+b+c},\qquad
 f=\frac{b-c\pm\sqrt{2b^2+2c^2-a^2}}{a+b+c}.
\end{equation}
This proves rationality of the first two medians for \eqref{sides}. Conversely, if these medians are
rational, either root in each formula gives rational parameters. The two rows are independent by the
argument in Lemma~\ref{propagation}, so the original triple is recovered up to a nonzero rational
factor.

Clearing denominators in $R(t)$ and dividing by the common factor gives
\begin{equation}\label{coeff}
 (U,D,V)=\frac{1}{g}(A^2+2AB-B^2,\ A^2+B^2,\ A^2-2AB-B^2),
\end{equation}
where $g$ is given in \eqref{defD}. Indeed, an odd prime dividing all three entries before
division would divide both $4AB$ and $A^2+B^2$, contrary to coprimality. For odd $A,B$
all three entries are even and $s_2\equiv2\pmod4$. With opposite parity $s_2$ is odd.
Consequently $g=\gcd(r_2,s_2,t_2)$, $D=s_2/g$ is odd, and
\[
 Ua+Db+Vc=0,\qquad U^2+V^2=2D^2,\qquad
 \tfrac12\htq(t)^2\le D(t)\le 2\htq(t)^2,
\]
where $\htq(t)=\max(|A|,B)$. For example, $t=1/3$ gives $(r_2,s_2,t_2)=(-2,10,14)$
and $(U,D,V)=(-1,5,-7)$. At $t=2/3$ the primitive triple is $(7,13,-17)$.

\subsection*{The coefficient orbit}
Buchholz \cite[Section~5]{Buchholz} already uses the interchange of $p,q$ and the
map $(p,q)\mapsto(q-p,q+p)$ to reduce the computation of third-median curves up to
isomorphism. We use the induced transformations on a single parameter to organize
the rational-area tests.
For $t\notin\{0,1,-1\}$ put
\[
 \OO(t)=\left\{\pm t,\ \pm t^{-1},\
 \pm\frac{1-t}{1+t},\ \pm\frac{1+t}{1-t}\right\}.
\]
Writing $R(t)/\mu(t)=(u,1,v)$ identifies the line relation with the conic $u^2+v^2=2$. Its inverse is
$t=(u-v)/(2-u-v)$. The sole omitted point $(1,1)$ would give a signed sum of sides equal to zero. The
transformations $t\mapsto-t$ and $t\mapsto(1-t)/(1+t)$ act by $(u,v)\mapsto(v,u)$ and
$(u,v)\mapsto(-u,v)$. They generate all signed permutations. The orbit has eight elements since $uv=0$
has no rational solution on this conic and $u=\pm v$ gives only degenerate relations.
Since $\gcd(U,D,V)=1$, the least common denominator of $u=U/D$ and $v=V/D$ is $D$.
Signed permutations preserve this denominator. Hence $D(t')=D(t)$ for all $t'\in\OO(t)$.
Distinct orbits can have the same $D$, as for $65=1^2+8^2=4^2+7^2$.

This invariance is specific to the coefficient orbit. The same triangle can give
different denominators. For example, the two points
\[
 (1/3,2/5),\qquad (1/15,24/25)
\]
occur together in \cite[Table~4.5, p.~64]{Thesis} and in a single orbit of
$32$ parameter pairs in \cite[Section~4, p.~10]{BBSR}. The first coordinates give
$D(1/3)=5$ and $D(1/15)=113$, respectively.
\begin{lemma}\label{propagation}
If a perfect shape has either coordinate in $\OO(t)$, it has at least two rational-area parameter pairs
on each vertical line with first coordinate in $\OO(t)$ and likewise on every corresponding horizontal
line.
\end{lemma}
\begin{proof}
The map $(t,f)\mapsto(-f,-t)$ exchanges $a,b$ and fixes $c$. Thus we may start on a vertical line. For
any $t'$ in the orbit take the corresponding signed permutation $(x,z)$ of $(a,c)$ and put $y=b$, so
$R(t')\cdot(x,y,z)=0$. To satisfy the other relation $S(f')\cdot(x,y,z)=0$ we need
\[
 (x+y+z)f'^2+2(z-y)f'+x-y-z=0 .
\]
Its two roots are
\begin{equation}\label{roots}
 f'=\frac{y-z\pm\sqrt{2y^2+2z^2-x^2}}{x+y+z}.
\end{equation}
The denominator is nonzero by strict triangle inequalities. The radical is a positive rational doubled
median since all three medians are rational. The two coefficient rows cannot be proportional. Otherwise
a common row $(r,s,w)$ would satisfy $r^2+w^2=2s^2$ and $s^2+w^2=2r^2$, hence $r^2=s^2=w^2$, forcing a
degenerate signed relation. Their cross product therefore gives the desired shape up to nonzero rational
scale. The two roots are distinct.
\end{proof}

\subsection*{An exact test for a single class}
Let $\HH_t$ be the set of \emph{signed} projective triples $[a:b:c]$ obtained from $t$ and rational $f$
with $H\in\Q^{\times2}$. Let $\sigma[a:b:c]=[c:b:a]$. A perfect shape occurs in the orbit of $t$ if and
only if
\begin{equation}\label{match}
 \HH_t\cap\sigma(\HH_{-t})\ne\varnothing .
\end{equation}
Indeed a perfect shape can be put on $t$ by the lemma. Swapping $a,c$ gives the relation at $-t$ and
\eqref{roots} gives a corresponding point. Conversely, membership in the first set supplies the medians
to $a,b$, and membership in the second supplies those to $c,b$ for the same shape. In particular,
checking nonemptiness alone does not verify the required matching.

\subsection*{Two halves of an orbit}

We use two involutions from the symmetry group of B\'acskai et al.\ \cite[Section~3]{BBSR}.
In the notation of their equation~(6) and Table~2, these are $BKL$ and $AKL$, respectively.
Writing $\mathbf b(t,f)=(a,b,c)$, we obtain
\begin{align*}
 \mathbf b\left(-\frac1t,\frac{f+1}{f-1}\right)
 &=\frac{2}{t^2(f-1)^2}(a,-b,c),\\
 \mathbf b\left(\frac{1-t}{1+t},-\frac1f\right)
 &=\frac{2}{f^2(t+1)^2}(-a,b,c).
\end{align*}
Both maps also reverse the signs of the two signed medians up to the indicated scale.
Their denominators do not vanish at a nondegenerate point. Neither
changes the underlying triangle up to similarity. In particular both preserve the rational-area
condition. Thus for
\[
 \mathcal B(t)=\left\{t,-\frac1t,\frac{1-t}{1+t},\frac{1+t}{t-1}\right\}
\]
the four corresponding vertical sections all have a rational-area point or all have none. Their matching
horizontal lines have coordinates in $-\mathcal B(t)$ by the exchange of $a,b$. There is a disjoint
partition
\[
 \OO(t)=\mathcal B(t)\sqcup\mathcal B(-t).
\]
Changing signs only accounts for one half. Interchanging the outer sides in Lemma~\ref{propagation} also
requires the missing median.

In what follows a half-orbit refers to one of these sets of four. Its associated coordinate lines
consist of four vertical lines and their four horizontal images. The values $0,\pm1$ have $D=1$ and give
$H=0$ identically, as is also clear from \eqref{heron}.

\section{A square-class calculation for a fixed section}\label{classes}
Fix a reduced $t=A/B$ with $D>1$. The following eight forms in the first numerator and denominator will
control the primes in the calculation.
\begin{equation}\label{ell}
(\ell_0,\ldots,\ell_7)=(A,B,A-B,A+B,3A-B,2A-B,A+2B,A+3B).
\end{equation}

Write $f=m/n$ with $\gcd(m,n)=1$ and $n>0$. Let $C=-AB(A-B)(A+B)$ and define $F_i=a_i m+b_i n$ by
\begin{equation}\label{forms}
\begin{aligned}
(F_0,F_1,F_2,F_3)&=(n,m,m-n,m+n), \\
(F_4,F_5)&=((3A-B)m+(A+B)n,\ Bm-(A+B)n), \\
(F_6,F_7)&=(2Bm+(A+B)n,\ Bm+(2A-B)n).
\end{aligned}
\end{equation}
Homogenizing the right-hand side of the equation for the curve $C$ on
p.~13 of B\'acskai et al.\ \cite[Section~6]{BBSR} gives
\begin{equation}\label{heron}
B^8n^8H(A/B,m/n)=16C\prod_{i=0}^7F_i.
\end{equation}
Here $F_0=n$ accounts for the root at infinity, and the sign in our coefficient $C$
comes from writing $F_5/(Bn)=f-t-1$. Write $\Delta_{ij}=a_ib_j-a_jb_i$ for the determinant of two rows. Before
removing contents, the determinants $\Delta_{ij}$ for $j>i$ are as follows, in order of increasing $j$.
\[
\begin{array}{c|rrrrrrr}
 i&\multicolumn{7}{c}{\Delta_{i,i+1},\ldots,\Delta_{i7}}\\ \hline
 0&-1&-1&-1&-\ell_4&-B&-2B&-B\\
 1&-1&1&\ell_3&-\ell_3&\ell_3&\ell_5\\
 2&2&4A&-A&\ell_7&2A\\
 3&-2\ell_2&-\ell_6&\ell_2&2\ell_2\\
 4&-3A\ell_3&3\ell_2\ell_3&6A\ell_2\\
 5&3B\ell_3&3AB\\
 6&3B\ell_2
\end{array}
\]
For the descent in this section assume all determinants are nonzero. Divide each row by its positive
content, transferring that content to $C$. Continue to use $F_i,C,\Delta_{ij}$ for the resulting
quantities. Set
\[
 S=\{p:p\text{ prime},\ p\mid 2C\prod_{i<j}\Delta_{ij}\}.
\]
If a prime outside $S$ divides two values $F_i,F_j$, invertibility modulo $p$ forces $p\mid m,n$. Hence
if $C\prod_i F_i$ is a nonzero square, each $F_i$ has even valuation outside $S$.

Write $[x]$ for the class of $x$ modulo nonzero squares and $\sfree(x)$ for its signed squarefree
representative over $\Q$. Normalize by $\delta_i=[F_0F_i]$, so a common rescaling of the input has no
effect. Define eight comparison vectors
\begin{equation}\label{branch}
z_i^{(j)}=\Delta_{ji}\quad(i\ne j),\qquad z_j^{(j)}=C\prod_{i\ne j}\Delta_{ji},\qquad B_j=([z_0^{(j)}z_i^{(j)}])_i.
\end{equation}

At the zero of $F_j$ the other forms evaluated at $(-b_j,a_j)$ equal $\Delta_{ji}$. The replacement for
the zero factor is the class forced by the square condition. A nondegenerate point might have the same
vector as a branch, so a further argument will be necessary.

\subsection*{A finite local calculation}
For $p\in S$ use the projective charts $(u,1)$ and $(1,pu)$ with $u\in\Z_p$. Their rescalings preserve
$\delta$. Use $c_p=3$ at $2$ and $c_p=1$ otherwise. On a residue disc of precision $k$ each linear form
varies by a multiple of $p^k$. If its value $v$ at the centre satisfies $v\ne0$ and $v_p(v)+c_p\le k$,
its square class is fixed because $1+p^{c_p}\Z_p$ consists of squares.

Subdivide into $p$ smaller discs whenever more than one class remains unknown. Put
$h=\max_{i<j}v_p(\Delta_{ij})$. At precision $h+c_p$, two unknown classes would imply that two values
are divisible by $p^{h+1}$, forcing their determinant to have valuation at least $h+1$ by primitivity of
the input. This proves termination. A single missing class is forced by $[C\prod_iF_i]=1$. If all are
fixed, discard the disc if this condition fails. This only needs to give a superset of possible local
vectors.

The procedure works for any even number of primitive forms with distinct projective roots. At an odd
prime, a local square class is encoded by the valuation parity and the quadratic character of the unit.
At $2$, one needs the valuation parity and the odd unit modulo $8$. Multiplying classes amounts to
adding binary vectors, using $3$ and $5$ for the two generators of the odd units modulo $8$.

For the real place, order the finite roots and use the sign vector of each interval with positive
product. For each $p\in S$, form the possible columns $(v_p(\delta_i)\bmod 2)_i$ from the local list. A
sign column and one column per prime specify a rational vector. Retain it only if its full local images,
including the units, occur in the local lists. The same test at further primes may reduce the list
again.

\subsection*{From a surviving vector to a cubic}
Suppose $(\delta_i)=B_j$. Choose four distinct indices $(i,k,l,s)$ and put
\begin{equation*}
d=\sfree(z_i^{(j)}z_k^{(j)}z_l^{(j)}z_s^{(j)}),\qquad T^2=d\,\frac{F_iF_kF_lF_s}{F_i^4}.
\end{equation*}
Since the normalization factor occurs four times, $T$ is a nonzero rational number up to sign. Let
$u=d\Delta_{il}\Delta_{is}$. The substitutions $x=uF_k/F_i$, $y=u\Delta_{ik}T$ give
\begin{equation}\label{cub}
y^2=x(x+d\Delta_{is}\Delta_{lk})(x+d\Delta_{il}\Delta_{sk}).
\end{equation}
Indeed $\Delta_{ik}F_l=\Delta_{il}F_k+\Delta_{lk}F_i$, and the analogous identity holds for $F_s$. The
point so obtained has $y\ne0$.

The roots are distinct since $\Delta_{il}\Delta_{sk}-\Delta_{is}\Delta_{lk}=-\Delta_{ik}\Delta_{ls}$.
Divide the roots by the largest square in their common divisor and scale the ordinate by the
corresponding cube. We may also translate the least root to zero. Write the resulting integral roots as
$e_1<e_2<e_3$.

\subsection*{Descent map} Complete $2$-descent \cite[Proposition~X.1.4]{Silverman} embeds $E(\Q)/2E(\Q)$
in two copies of $\Q^\times/\Q^{\times2}$ via $([x-e_1],[x-e_2])$. The third class is their product. At
a root $e_i$ replace the vanishing factor by $\prod_{j\ne i}(e_i-e_j)$, and use the identity at
infinity. Since all two-torsion is rational, the image has dimension $2+\operatorname{rank}E(\Q)$ over
$\F_2$.

The first class is positive at the real place. A prime not dividing a root difference can divide at most
one factor for integral $x$, and for $v_p(x)<0$ all three valuations are equal and even. Thus both
classes are supported on the prime divisors of the differences. If their number is $s_0$, there are
$1+2s_0$ binary unknowns including the sign of the second class.

For convenience one may always include $2$ in the support. For each prime of the support, apply the disc calculation to
\[
 Z,\quad X-e_1 Z,\quad X-e_2 Z,\quad X-e_3 Z
\]
with constant $1$. Normalizing by $Z$ gives the classes of $x-e_i$ for $x=X/Z$. At a root the forced
class is the one in the descent map, and at infinity all three normalized classes are trivial. For each
linear functional over $\F_2$ that vanishes on the local list, its pullback to the global unknowns gives
a necessary homogeneous equation. Taking the linear span of a list can only enlarge the bound.

If the resulting binary matrix has nullity two, the rank is zero. To determine the torsion we count
points at odd primes of good reduction. Reduction is injective on rational torsion at such primes
\cite[Theorem~19.5]{Stoll}. If the counts have greatest common divisor four, the only rational points
are the three roots and infinity. This contradicts $y\ne0$ in \eqref{cub}.

\section{The finite range of coefficient denominators}\label{finite}

\subsection*{Representatives}
Each orbit has exactly one reduced $h/k$ with $0<h<k$ and $h,k$ of opposite parity. In fact the two
members in $(0,1)$ are related by $(1-t)/(1+t)$, which switches the two parity types after reduction.
Thus the orbit coefficients are precisely the primitive norms $h^2+k^2$ with $h,k$ as above, counted
with their representations. Enumeration gives
\[
\begin{array}{c|rrr}
\text{Range}&\text{Orbits}&\text{Coordinates}&\text{Coordinate lines}\\\hline
1<D\le100&16&128&256\\
1<D\le400&63&504&1008
\end{array}
\]
A second enumeration checks coverage using $\htq(t)\le\lfloor\sqrt{2D}\rfloor$. For $D\le100$ take the representatives
\[
 2,\ \frac23,\ \frac14,\ \frac34,\ \frac25,\ \frac16,\ \frac45,\ \frac27,\
 \frac56,\ \frac47,\ \frac18,\ \frac38,\ \frac29,\ \frac67,\ \frac58,\ \frac49.
\]
For $100<D\le400$ use $h/k$ except at $(h,k)=(7,8),(5,16),(4,17)$, where we take $k/h$. None of these 63
selected sections has a repeated branch.

In fact, the number of orbits of denominator $d>1$ is zero unless every prime dividing $d$ is $1$ modulo
$4$, in which case it equals $2^{\omega(d)-1}$, where $\omega$ counts distinct prime divisors. Indeed
$d$ is an odd primitive sum of two squares. In $\Z[\sqrt{-1}]$, primitivity assigns the entire power of
each split prime to one of the two conjugate factors. This gives $2^{\omega(d)}$ representations up to
units with positive ordered coordinates. Interchanging the coordinates halves the count.

\subsection*{The cases \texorpdfstring{$D=5$ and $D=13$}{D = 5 and D = 13}}
Buchholz \cite[Section~4.7, p.~65, eq.~(4.8)]{Thesis} observed that the degree in $f$ drops
from seven to six at $t=1/3$. Indeed, the factor $(3t-1)f+t+1$ becomes constant.
Our exclusion of perfect shapes at $t=1/3$ uses a different member of its coefficient orbit.
Here the relation is $-a+5b-7c=0$. Applying \eqref{inverse} to $(73,51,26)$ gives $f=2/5$ and
$-1/15$. The squared doubled median to the last side is $15184$, which is not a square. To deal with
\emph{all} possible perfect shapes on the section, it suffices to exclude $t=2$ by
Lemma~\ref{propagation}. For $t=2/3$ we can apply the calculation directly. At $t=2$ the eight forms are
\[
 n,\ m,\ m-n,\ m+n,\ 5m+3n,\ m-3n,\ 2m+3n,\ m+3n.
\]
Here $C=-6$ and $S=\{2,3,5\}$. At $t=2/3$ the last four forms are $3m+5n,3m-5n,6m+5n,3m+n$, with $C=30$
and $S=\{2,3,5,11\}$. From $588$ and $3\,584$ preliminary column choices respectively, the unit tests
leave exactly the eight branch vectors in each case.

At $t=2$, the vector $B_0$ has signed representatives
\[
 (1,-15,-15,-15,-3,-15,-30,-15).
\]
For the indices $0,1,2,4$ this gives $d=-3$ and $T^2=-3f(f-1)(5f+3)$. With $X=15-15f$ and $Y=15T$, we
obtain $Y^2=X(X-15)(X-24)$. There are seven binary unknowns in the descent, one sign and two valuations
for each of $2,3,5$. Five independent conditions suffice. At $7$ the reduced curve has just four points
including infinity. The same computation is carried out for each branch using a suitable choice of four
factors.

Table~\ref{two} gives all sixteen calculations. The indices are in the order $(i,k,l,s)$. The last pair
in each group is the pair of positive roots after translation and scaling, so the equation is
$y^2=x(x-e_2)(x-e_3)$. In each case the nullity is two and the reduction bound is four.

\begin{table}[htbp]
\centering\small
\caption{Covers for the two smallest coefficient denominators.}\label{two}
\begin{tabular}{@{}crrrcrrr@{}}
\toprule
&\multicolumn{3}{c}{$t=2$}&\phantom{X}&\multicolumn{3}{c}{$t=2/3$}\\
\cmidrule(lr){2-4}\cmidrule(lr){6-8}
$j$&Indices&$d$&$(e_2,e_3)$&&Indices&$d$&$(e_2,e_3)$\\
\midrule
0 & 0124 & -3 & $(15,24)$ && 0124 & 5 & $(25,40)$ \\
1 & 0124 & 2 & $(6,16)$ && 0136 & 30 & $(30,180)$ \\
2 & 0126 & 3 & $(9,15)$ && 0125 & 330 & $(990,1650)$ \\
3 & 0135 & -3 & $(9,12)$ && 0134 & 15 & $(30,75)$ \\
4 & 0124 & 2 & $(6,16)$ && 0124 & 10 & $(50,80)$ \\
5 & 0156 & -1 & $(6,9)$ && 0125 & 5 & $(15,25)$ \\
6 & 0156 & 10 & $(30,90)$ && 0167 & 110 & $(990,1650)$ \\
7 & 0127 & -2 & $(2,8)$ && 0137 & 5 & $(10,15)$ \\
\bottomrule
\end{tabular}
\end{table}
\begin{proof}[Proof of Theorem~\ref{bound}]
For each representative $t$ use both $t$ and $-t$, giving $126$ half-orbits. Five contain the following
explicit points. The three shapes are the first three examples in
\cite[Table~4.2, p.~59]{Thesis}. We give the absolute sides after rescaling to coprime integers and the area at that scale.
This divides the sides in Buchholz's table by two and the areas by four, up to a permutation
of the sides. See also \cite[Table~4]{BBSR}.

\begin{center}
\begin{tabular}{@{}rrrrr@{}}
\toprule
$D$ & $t$ & $f$ & $(|a|,|b|,|c|)$ & area\\
\midrule
5   & $1/3$  & $2/5$  & $(73,51,26)$ & $420$\\
29  & $-2/5$ & $-1/3$ & $(51,73,26)$ & $420$\\
113 & $-8/7$ & $2$    & $(51,73,26)$ & $420$\\
281 & $-16/5$ & $-5/2$ & $(875,626,291)$ & $55\,440$\\
305 & $-17/4$ & $3/88$ & $(1241,4368,3673)$ & $2\,042\,040$\\
\bottomrule
\end{tabular}
\end{center}

For each of the other $121$ half-orbits the program \texttt{verify\_D.py} uses the indicated
representative, including its sign, to carry out Section~\ref{classes}. In all cases the determinants
are nonzero. After the tests in $S$ we take additional primes outside $S$ in increasing order up to $47$
until only the branch vectors remain. For example, at $t=8/11$ the twelve vectors surviving $S$ reduce
to eight at $7$. The program checks equality of sets with $\{B_0,\ldots,B_7\}$, including distinctness.

For every resulting branch, try the $\binom84$ increasing quadruples in lexicographic order. For each
cubic take good primes between $5$ and $97$ in increasing order, stopping when the gcd reaches four.
Keep the first quadruple for which the reduction bound is four and the descent matrix has nullity two.
This succeeds in all $121\cdot8=968$ cases. Each corresponding half-orbit therefore contributes four
empty vertical and four empty horizontal lines. The five witnessed half-orbits account for the other
$40$ lines. The same enumeration through $100$ has $30$ empty and two represented half-orbits.

Since the five witnesses have distinct denominators, no orbit has both halves represented.
Lemma~\ref{propagation} excludes every orbit in the range for perfect shapes. This proves both
coordinate bounds.
\end{proof}

In particular $\htq(t),\htq(f)\ge15$ for a perfect shape. The numerical equality between the number of
cubic certificates and the number of empty coordinate lines comes from two different counts. There are
eight branches per tested section and eight lines per half-orbit.

\section{Four families of empty sections}\label{families}
For $A,B>0$ we now impose prime conditions on the eight forms $\ell_i$ of \eqref{ell}.

Set $M=2^{14}3^5 5^4\cdot7\cdot11\cdot13\cdot19$. Fix a row of Table~\ref{seeds}. Throughout that row
impose the conditions
\begin{equation}\label{family}
A/B\in I_0,\qquad (A,B)\equiv(A_0,B_0)\pmod M,\qquad P_i=\ell_i(A,B)/c_i,
\end{equation}
where all eight $P_i$ are distinct positive primes greater than $31$. Each reference pair itself
satisfies these conditions. In particular $\gcd(A,B)=1$, since $c_0,c_1$ are coprime, their prime
divisors are small, and $P_0\ne P_1$.
\begin{table}[htbp]
\centering\small
\caption{Intervals, reference pairs and signed divisors, indexed from zero.}\label{seeds}
\begin{tabular}{@{}ccc@{}}
\toprule
$I_0$ & $(A_0,B_0)$ & $(c_0,\ldots,c_7)$ \\
\midrule
$(1,\infty)$ & $(328,37)$ & $(8,1,3,5,1,1,6,1)$ \\
$(1/2,1)$ & $(194,305)$ & $(2,5,-3,1,1,1,12,1)$ \\
$(1/3,1/2)$ & $(258,647)$ & $(6,1,-1,5,1,-1,16,3)$ \\
$(0,1/3)$ & $(134,1019)$ & $(2,1,-15,1,-1,-1,12,1)$ \\
\bottomrule
\end{tabular}
\end{table}

\begin{theorem}\label{uniform}
For every pair satisfying \eqref{family}, the section $t=A/B$ has no nondegenerate rational-area point over $\Q$.
\end{theorem}

For example the first pair gives the eight primes
\[
 (41,37,97,73,947,619,67,439).
\]
The integers $c_i$ absorb the fixed small factors of $\ell_i$. The modulus $M$ fixes the local
computations at small primes. We call the remaining primes $P_i$ moving primes. The key point is to
transfer the computation at one pair to every pair in the same row without assuming the individual
quadratic characters between the moving primes are constant.

\subsection*{Valuation parities at the moving primes}

The forms are primitive under \eqref{family}. Indeed, $A$ is even, $B$ odd and coprime to $A$, and the
only possible common factor of $3A-B,A+B$ divides $4$ and is odd.

For the remainder of this section suppose that $f=m/n$ is in lowest terms, $n>0$, and
$H(A/B,f)\in\Q^{\times2}$. By \eqref{heron}, $C\prod_iF_i$ is a nonzero square.

All determinants are nonzero signed monomials in $2,3,5,P_0,\ldots,P_7$, by the determinant
table and $\ell_i=c_iP_i$. The certificate checks the $28$ identities by interpolation.
A prime outside this set divides neither $C$ nor any determinant, so it divides at most
one $F_i$ by coprimality of $m,n$. The square condition forces its valuation in each $F_i$ to be even.
\begin{lemma}\label{mov}
If $H(A/B,f)\in\Q^{\times2}$, then at each $P_r$ the valuation parities of $(\delta_i)$
agree with those of some $B_j$. The index $j$ may depend on $r$.
\end{lemma}
\begin{proof}
The nonsingleton classes of proportional forms modulo $P_r$ are listed below. A string denotes a set of
indices. Within each class all pairwise determinants have valuation one. Outside these classes all other
pairs have unit determinant.
\begin{center}\small
\begin{tabular}{@{}ccccccccc@{}}
\toprule
$r$ & $0$ & $1$ & $2$ & $3$ & $4$ & $5$ & $6$ & $7$ \\
\midrule
Indices & 2457 & 0567 & 3467 & 1456 & 04 & 17 & 35 & 26 \\
\bottomrule
\end{tabular}
\end{center}

For $r<4$ we have $v_{P_r}(C)=1$. At least one form vanishes modulo $P_r$. A single vanishing form has
odd valuation. If the four forms in the indicated class vanish, at most one has valuation greater than
one, since the determinant of two such rows would be divisible by $P_r^2$. The sum must be odd, so
precisely one valuation is even. Both patterns agree with \eqref{branch}, taking the exceptional index
as $j$ in the fourfold case.

For $r\ge4$ the constant is a unit. A lone vanishing form must have even valuation. If two vanish, at
least one valuation equals one and the other must be odd. These give the zero pattern and the pattern of
the indicated pair. Normalizing by the first entry preserves the assertion.
\end{proof}

\subsection*{Local lists at fixed primes} For $p=2$ put $c=3$ and otherwise put $c=1$. Local classes are
determined by valuation parity together with the odd part modulo $8$ at $2$ or the quadratic character
of the unit part at an odd prime. In particular $1+p^c\Z_p$ consists of squares. Put
$h=\max_{i<j}v_p(\Delta_{ij})$.

A primitive pair, up to multiplication by a unit, has the form $(u,1)$ or $(1,pu)$ over $\Z_p$. If
$v_p(F_j)\ge h+c$, it is congruent modulo $p^{h+c}$ to a unit times $(-b_j,a_j)$. Every other factor has
the class of the corresponding determinant times the same unit. The missing class is forced by
\eqref{heron} and also carries this unit, since there are seven other factors. Normalization cancels it.
Thus the vector is the local image of $B_j$.

Otherwise all valuations are at most $h+c-1$, so enumerating $u$ modulo $p^{h+2c-1}$ preserves every
unit class. Retain the rows for which $C\prod_iF_i$ is a local square. Together with the branch vectors
this gives a complete upper bound at $p$.
\begin{lemma}\label{sieve}
For every pair satisfying \eqref{family} and every $f\in\Q$ with $H(A/B,f)\in\Q^{\times2}$,
there is a single $j\in\{0,\ldots,7\}$ for which $(\delta_i)=B_j$ over $\Q$.
\end{lemma}
\begin{proof}
At the real place order the seven finite roots of the forms and retain the four intervals of positive
sign in \eqref{heron}. The order and signs are constant in each interval $I_0$, since no determinant or
leading coefficient of a finite root vanishes there. At $2,3,5,7,11$ the respective upper bounds for $h$
are $5,2,1,0,0$. These follow from the determinant factorizations. The local lists are identical to
those at the reference pair, using the same labels for the primes. In fact the congruences on $A,B$ fix
the forms modulo $p^{h+2c-1}$ and fix the unit class and valuation of $C=-\ell_0\ell_1\ell_2\ell_3$.
They also fix the residues of $P_i$ modulo $2^{10},3^4,5^3,7,11,13,19$ because the maximal valuations of
the $c_i$ at $2,3,5$ are $4,1,1$.

A global vector is encoded by twelve columns of eight bits, one for the sign and one for each of the
eleven primes. Each column records the exponent modulo two in each coordinate. Take the four real sign
patterns, the $16,8,8$ local rows at $2,3,5$, respectively, and the possible parity columns
of Lemma~\ref{mov}. The last eight columns have $8,8,8,8,2,2,2,2$ choices. Match the unit parts at
$2,3,5$ simultaneously, and then impose the unit conditions at $7,11$. The resulting counts are given in
Table~\ref{counts}.
\begin{table}[htbp]
\centering\small
\caption{Successive numbers of global vectors.}\label{counts}
\begin{tabular}{@{}cccc@{}}
\toprule
Reference pair & After $2,3,5$ & After $7$ & After $11$ \\
\midrule
$(328,37)$ & 26 & 16 & 8 \\
$(194,305)$ & 26 & 12 & 8 \\
$(258,647)$ & 22 & 10 & 8 \\
$(134,1019)$ & 24 & 8 & 8 \\
\bottomrule
\end{tabular}
\end{table}

The eight final vectors agree entry by entry with \eqref{branch}. This finite comparison is implemented
in \texttt{area\_certificate}. It uses only the prescribed residues and the factorizations of
determinants, so the calculation holds on every section of the family.
\end{proof}

\section{Uniform descent on the elliptic curves}\label{descent}

For each vector identified by Lemma~\ref{sieve}, choose the ordered indices for \eqref{cub} from
Table~\ref{covers}. The row numbers refer to Table~\ref{seeds}.

\begin{table}[htbp]
\centering\small
\caption{Indices for the quartic covers in branch order.}\label{covers}
\begin{tabular}{@{}ccccccccc@{}}
\toprule
Row & $j=0$ & $1$ & $2$ & $3$ & $4$ & $5$ & $6$ & $7$ \\
\midrule
1 & 0124 & 0136 & 0127 & 0137 & 0147 & 0145 & 1346 & 0137 \\
2 & 0345 & 1457 & 2356 & 1357 & 0345 & 1357 & 0136 & 0137 \\
3 & 0247 & 1236 & 0246 & 2346 & 0146 & 0125 & 0246 & 1237 \\
4 & 0257 & 0124 & 0234 & 0234 & 1346 & 0456 & 0456 & 0247 \\
\bottomrule
\end{tabular}
\end{table}

Each root difference is a signed monomial in $2,3,5,P_0,\ldots,P_7$, by \eqref{cub} and the determinant
identity of Section~\ref{classes}. This includes the twist $d$, since its exponents are the parities in
the product defining it. The prime labels are distinct, so dividing the roots by their common square
uses the same exponents throughout the row. Each difference keeps its sign. Thus the order of the roots
is fixed, and we use the sorted roots without translation.

\subsection*{Fixed primes} At $2,3,5$ use the same precision argument as above, now with
$h=\max_{i<j}v_p(e_j-e_i)$. The unscaled differences have maximal valuations bounded by $5,3,2$
respectively. The scaled roots are still integral monomials in the prime labels, so the precision fixed
by \eqref{family} suffices. For $v_p(x)\le-c$ all three classes coincide and must be trivial. For
$x=w/p^a$ with $1\le a<c$, enumerate units $w$ modulo $p^c$ and use the classes of $p^a(w-p^ae_i)$. The
integral cases and the root substitutions complete the lists.

\subsection*{Quadratic characters at moving primes}
Let $L_i=(\alpha_i,\beta_i)$ be the coefficient row of $\ell_i$. Modulo $P_i$ one has
\[
 (A,B)\equiv\lambda_i(-\beta_i,\alpha_i),\qquad
 P_j\equiv\lambda_i\det(L_i,L_j)/c_j\quad(j\ne i)
\]
with $\lambda_i\ne0$ in $\F_{P_i}$. The absolute determinants here belong to $\{1,2,3,4,5,7,10\}$.
Quadratic reciprocity and the fixed residues determine the characters of these signed determinants and
of the $c_j$. Consequently, relative to the reference pair, all the off-diagonal symbols $(P_j/P_i)$ in
a fixed row $i$ change by one common sign $\epsilon_i$. The product of opposite symbols is fixed by the
residues modulo $4$, hence $\epsilon_i\epsilon_j=1$ for all $i\ne j$. There are at most two patterns. We
test both. In the second pattern the unit bit at $P_i$ of any monomial is changed by the sum, modulo
two, of its exponents at $P_j$ for $j\ne i$. This rule is applied both to the local root images and to
the global generators.

For each moving prime in the support of a cubic, the sorted valuations of the three root differences are
$(0,0,1)$, $(1,1,1)$ or $(1,1,2)$. These lists are checked from the monomials at the reference pairs. In
the last two cases the three root images have parity vectors given by the three permutations of
$(0,1,1)$, using the product convention at a root. Together with infinity they give four distinct
images. This is the full local image since $|E(\Q_p)/2E(\Q_p)|=4$ at odd $p$ with full rational
two-torsion. Indeed multiplication by two is bijective on a sufficiently small open formal subgroup. On
the finite quotient the cokernel has the size of the kernel, and each element killed by two lifts to a
two-torsion point by this bijectivity.

In the case $(0,0,1)$ two roots coincide modulo $p$. Include the root images and their products with the
vector placing the same nonsquare unit on the coincident pair and $1$ on the third factor. For integral
$x$ away from the pair, the two factors have equal unit classes, and the third class is trivial. Near
the pair both valuations are odd, since the smaller one is $1$ and the sum is even. The third factor has
fixed class, so the two possibilities differ by exactly this unit vector. Negative valuations give the
identity.
\subsection*{Finite verification} At each prime the certificate forms every binary linear functional
vanishing on the allowed local list. Pulling these functionals back to the global unknowns gives
necessary homogeneous linear equations. Taking the span of a list can only enlarge the upper bound. The
routine \texttt{descent} computes its nullity by binary elimination. For all $32$ choices and both signs
the nullity is $2$. Thus every curve has rank zero.

At $7,11,13,19$ the roots are pairwise distinct modulo the prime and the reduced equations are fixed by
\eqref{family}. Direct point counts, including infinity, have greatest common divisor $4$ for every row.
For instance the first cover of the first family gives $4,16,8,16$. Rational torsion injects under good
reduction at these odd primes \cite[Theorem~19.5]{Stoll}. There are already four rational points of
order dividing two.
\begin{proof}[Proof of Theorem~\ref{uniform}]
By Lemma~\ref{sieve} a nondegenerate solution would give one of the points of \eqref{cub} with nonzero
ordinate. The rank and torsion computations show that the only rational points are infinity and the
three roots, a contradiction.
\end{proof}

\section{Counting distinct coefficient denominators}\label{norms}

\subsection*{Prime values in a fixed rectangle}
Suppose first that $I$ meets the positive axis. Choose a row of Table~\ref{seeds} with $I\cap I_0$
nonempty. Take a closed rectangle $R$ of positive area inside
\[
 \{(x,y):x,y>0,\quad 1<x^2+y^2<2,\quad x/y\in I\cap I_0\}.
\]
Put $X=\sqrt Y$ and write $A=A_0+Mu$, $B=B_0+Mv$. Let $\mathcal P$ be the pairs $(A,B)\in XR$ satisfying
all the conditions in \eqref{family}. Each such pair has $A$ even and $B$ odd, and therefore
$D(A/B)=A^2+B^2$. Theorem~\ref{uniform} gives $N(A/B)=0$.

\begin{lemma}\label{primecount}
As $Y\to\infty$,
\[
 |\mathcal P|\sim
 \frac{\operatorname{area}(R)}{M^2}
 \left(\prod_p\beta_p\right)\frac{X^2}{(\log X)^8},\qquad
 \beta_p=\begin{cases}
 (1-1/p)^{-8}&p\mid M,\\
 (1-7/p)(1-1/p)^{-7}&p\nmid M .
 \end{cases}
\]
In particular the constant is positive.
\end{lemma}
\begin{proof}
The $P_i$ are integral affine-linear forms in $(u,v)$ with pairwise nonproportional linear parts. Each
has size comparable to $X$ throughout the indicated region. For $p\mid M$, each $M/c_i$ is divisible by
$p$ and the reference values are units. For $p\nmid M$ the change to $(A,B)$ is bijective modulo $p$,
and the zero lines of the eight forms are distinct by the determinant list for the $L_i$. They contain
$1+8(p-1)$ pairs in total. Normalizing the density of the complement by $(1-1/p)^8$ gives the displayed
factors. They are positive since $p\nmid M$ implies $p\ge17$, and are $1+O(p^{-2})$ away from the
divisors of $M$.

The preimage of $XR$ in $(u,v)$ is a convex region of area $X^2\operatorname{area}(R)/M^2$ in a box of
side $O(X)$. The linear-forms theorem of Tao and Ter\"av\"ainen \cite[Theorem~1.6]{TT} gives the stated
main term without the logarithmic denominator for the sum weighted by $\prod_i\Lambda(P_i)$, where
$\Lambda$ denotes the von Mangoldt function. Each fixed value of one form occurs $O(X)$ times. Proper
prime powers thus contribute $O(X^{3/2}(\log X)^9)$, and equalities between two forms contribute
$O(X(\log X)^8)$ on finitely many lines. On the remaining prime tuples each weight is $(\log
X)^8(1+O_R(1/\log X))$. This proves the asymptotic.
\end{proof}

\subsection*{A sieve for repeated norms}
To count distinct values of $D$, we estimate the number of pairs of representations of one norm. We use
the classical parametrization of equal sums of two squares, as in the work on prime coordinates of
Rieger \cite{Rieger} and Sedunova \cite{Sed}. In a related problem, Blomer and Br\"udern \cite{BB}
show that almost all triples of representations of the same integer as a sum of two prime squares
are diagonal. Here we compare two representations and require sixteen linear forms to take prime
values. We give the upper-bound sieve to make its uniformity in the coefficients explicit.

\begin{lemma}\label{selberg}
Let $L$ be sufficiently large, $L^{1/3}\le X\le 2L$, and let $R_1,\ldots,R_{16}$ be integral homogeneous
linear forms in two variables. Suppose the product $D_*$ of their pairwise determinants satisfies
$0<|D_*|\le C_0 L^{240}$. The number of pairs in $[1,X]^2\cap\Z^2$ for which $\prod_i R_i$ has no prime
divisor $17<p\le X^{1/20}$ with $p\nmid D_*$ is
\[
 \ll_{C_0} X^2\left(\frac{\log\log L}{\log L}\right)^{16}.
\]
\end{lemma}
\begin{proof}
Put $z=X^{1/20}$. In this proof all prime indices are restricted to the indicated primes, and divisor
sums to squarefree products of them, including $1$. At each such prime the union of the sixteen zero
lines has density $\rho(p)=(16p-15)/p^2$. Extend $\rho$ and $h(p)=\rho(p)/(1-\rho(p))$ multiplicatively.
By the Chinese remainder theorem and counting residue classes, the number of pairs for which
$d\mid\prod_i R_i$ is $X^2\rho(d)+O(Xd+d^2)$. Put $G=\sum_{d\le z}h(d)$ and choose Selberg weights
supported on $d\le z$ by
\[
 \lambda_d\rho(d)=G^{-1}
 \sum_{\substack{m\le z\\d\mid m}}\mu(m/d)\mu(m)h(m),
\]
where $\mu$ is the M\"obius function. Then $\lambda_1=1$ and $|\lambda_d|\le1$, since
\[
 |\lambda_d|G=\sum_{b\mid d}h(b)
 \sum_{\substack{n\le z/d\\(n,d)=1}}h(n)\le G .
\]
Indeed the products $bn$ are distinct and at most $z$. Majorizing the sifted indicator by
$(\sum_{d\mid\prod_iR_i}\lambda_d)^2$ gives at most $X^2/G+O(Xz^4+z^6)$ pairs. To see this, use
$1/\rho(n)=\sum_{r\mid n}1/h(r)$ and M\"obius inversion to obtain
\[
 \sum_{d,e\le z}\lambda_d\lambda_e\rho(\operatorname{lcm}(d,e))
 =\sum_{r\le z}\frac{1}{h(r)}
 \left(\sum_{\substack{d\le z\\r\mid d}}\lambda_d\rho(d)\right)^2
 =\frac{1}{G}.
\]
The inner sum is $\mu(r)h(r)/G$, and the error estimate follows from $\operatorname{lcm}(d,e)\le z^2$.

For sufficiently small fixed $\eta>0$, at least half the mass of $\prod_{p\le z^\eta}(1+h(p))$ lies on
$d\le z$. Indeed the mean of $\log d$ in its expansion is $\sum_{p\le z^\eta}\rho(p)\log p\ll\eta\log z$
by Chebyshev's estimate. Apply Markov's inequality. Since $1+h(p)=(1-1/p)^{-16}(1+O(p^{-2}))$, Mertens'
theorem gives
\[
 G\gg_{C_0}(\log z/\log\log L)^{16}.
\]
Here omitted primes up to $\log L$ cost at most a factor $O((\log\log L)^{16})$. For the larger omitted
primes, $\sum_{p\mid D_*,\,p>\log L}1/p\ll_{C_0}1$ by the bound on $|D_*|$. The error above is
negligible since $z=X^{1/20}$.
\end{proof}

\begin{proposition}\label{normcount}
For the pairs in Lemma~\ref{primecount},
\[
 \#\{A^2+B^2:(A,B)\in\mathcal P\}\sim |\mathcal P|\qquad(Y\to\infty).
\]
In fact all but $o(|\mathcal P|)$ of the selected pairs have a unique norm within $\mathcal P$.
\end{proposition}
\begin{proof}
Put $L=\lceil\sqrt{2Y}\rceil$ and $M_0=|\mathcal P|\gg_R L^2/(\log L)^8$. We bound the number of ordered
pairs in $\mathcal P^2$ with
\[
 A^2+B^2=C^2+E^2
\]
by $M_0+o(M_0)$. The diagonal contributes $M_0$. Off the diagonal interchange the pairs if necessary so
that $A>C$ and $E>B$. Write $A-C=gu$, $E-B=gv$ with $u,v$ positive and coprime. Then $u(A+C)=v(E+B)$, so
$A+C=hv$ and $E+B=hu$ with $h>0$. Thus
\begin{equation}\label{normpara}
 2(A,B,C,E)=(hv+gu,\ hu-gv,\ hv-gu,\ hu+gv).
\end{equation}
It follows that $\max(g,h)\max(u,v)\le2L$. If $\max(u,v)\le\sqrt L$, fix $(r,s)=(u,v)$ and vary $(g,h)$.
Otherwise fix $(r,s)=(g,h)$ and vary $(u,v)$. In both cases $j=\max(r,s)\le2\sqrt L$ and the two
variables lie in $[1,X]^2$ with $X=2L/j$.

Apply the eight forms $\ell_i$ to $2(A,B)$ and to $2(C,E)$. For coefficient rows $(a,b)$ and $(c,d)$
respectively, the resulting rows acting on the two variables are
\[
\begin{array}{c|cc}
 \text{Fixed pair}&2(A,B)&2(C,E)\\ \hline
 (u,v)&(ar-bs,as+br)&(-cr+ds,cs+dr)\\
 (g,h)&(ar+bs,as-br)&(-cr+ds,cs+dr).
\end{array}
\]
Within either list, determinants are nonzero multiples of $r^2+s^2$. Across lists they are
\[
 (ad\pm bc)(r^2-s^2)+2(ac\mp bd)rs
\]
with the upper signs in the first case. None vanishes identically, since
$(ad\pm bc)^2+(ac\mp bd)^2=(a^2+b^2)(c^2+d^2)>0$.

We claim that no cross determinant vanishes for a pair being counted. If the coefficient of $r^2-s^2$ is
zero, the mixed term cannot vanish. Otherwise, by the rational root theorem, a positive root $r/s$
written in lowest terms as $r_0/s_0$ has
\[
 1\le r_0,s_0\le |ad\pm bc|\le18.
\]
The congruences for the two selected pairs give $M\mid g$, since $g=\gcd(A-C,E-B)$. There are two cases.
\begin{itemize}
\item If $(r,s)=(u,v)$, then $u,v$ are already coprime and at most $18$. By \eqref{normpara},
\[
 2(A_0u-B_0v)\equiv 2(Au-Bv)=g(u^2+v^2)\equiv0\pmod M.
\]
The left side has absolute value less than $M$ by Table~\ref{seeds}. Thus $A_0u=B_0v$, impossible since
$A_0,B_0$ are coprime and both exceed $18$.
\item If $(r,s)=(g,h)$, then $s_0g=r_0h$ and $M\mid r_0h$. Hence \eqref{normpara} gives $M\mid 2r_0A$
and therefore $M\mid 2r_0A_0$. But $0<2r_0A_0<M$.
\end{itemize}
This proves the claim. We may discard any fixed pair giving a zero determinant before applying the sieve.

For every other fixed pair the determinant product is nonzero and $O(L^{240})$, since there are
$\binom{16}{2}=120$ determinants of degree two. Each of the sixteen values is $2c_i$ times a prime
$\gg_R L$, with $c_i$ supported on $2,3,5$. Lemma~\ref{selberg} therefore applies. Summing over all
$O(j)$ fixed pairs at each $j$, without any coprimality restriction, bounds the remaining contribution
by
\[
 \ll \sum_{j\le2\sqrt L} j(L/j)^2
       \left(\frac{\log\log L}{\log L}\right)^{16}
 \ll \frac{L^2(\log\log L)^{16}}{(\log L)^{15}}
 =o(M_0).
\]
Indeed, division by $M_0$ gives an upper bound of order
$(\log\log L)^{16}/(\log L)^7$, which tends to zero.
Let $r(d)$ count the selected pairs of norm $d$. We have proved
\[
 \sum_{d:\,r(d)\ge2}r(d)\le\sum_d r(d)(r(d)-1)=o(M_0).
\]
This proves both assertions.
\end{proof}
\begin{proof}[Proof of Theorem~\ref{main}]
For $I$ meeting the positive axis, Lemma~\ref{primecount} and Proposition~\ref{normcount} prove
\eqref{dyadic}. For a negative interval use the change $t\mapsto-1/t$ from Section~\ref{orbits} on its
positive inverse image. It preserves emptiness and $D$. Distinct denominators give distinct orbits and
distinct parameters. The exchange $(t,f)\mapsto(-f,-t)$ gives the horizontal assertion. In particular
the empty sections are dense. Taking $Y=X^2/4$ and using $\htq(t)^2\le2D(t)$ also gives
\[
 \#\{t\in I\cap\Q:\htq(t)\le X,\ N(t)=0\}\gg_I X^2/(\log X)^8.
\]
These estimates are asymptotic and provide no explicit initial value of $Y$.

\smallskip\noindent\emph{Density on the rational-area side.}

The classical Buchholz--Rathbun curve \cite{BR98} $\mathcal C_4$ has equation
\begin{equation}\label{c4}
t^2 f-tf^2+tf+2t-2f-1=0.
\end{equation}
It is birational over $\Q$ to $y^2+xy=x^3+x^2-2x$, of rank one \cite[equations (1.17)--(1.18)]{Hone}. To
use the entire real curve, put $z=tf$ and $h=t-f$. Then $(h+1)(z+2)=3$. Substitution into the Heron
product gives
\begin{equation}\label{hsq}
H(t,f)=\left(\frac{36z(z-1)(z+1)^2(z+3)}{(z+2)^3}\right)^2.
\end{equation}
For instance, $(t^2-1)(f^2-1)=(z-1)^2-h^2$. The two other paired factors satisfy
\begin{equation*}
\begin{aligned}
(3z+h+1)(-h-1)&=-9(z+1)^2/(z+2)^2, \\
(t+2f+1)(f+2t-1)&=9z(z+1)(z+3)/(z+2)^2.
\end{aligned}
\end{equation*}
These identities also follow by expanding \eqref{sides}. Only finitely many points of \eqref{c4} make
the right side of \eqref{hsq} zero.

The identity component of a real elliptic curve is a circle and the component group has order at most
two. The even multiples of a rational point of infinite order are dense in the identity component.
Translating by a rational point therefore yields density in every component containing a rational point.
We apply this to the smooth projective cubic \eqref{c4}.

For each $t\ne0$ the real branch
\begin{equation*}
f_+(t)=\frac{t^2+t-2+\sqrt{t^2(t+1)^2+4(t-1)^2}}{2t}
\end{equation*}
continues to the rational point $[1:1:0]$ as $t$ tends to either end of the real line. The discriminant
is strictly positive. Consequently every open interval of first coordinates contains infinitely many
rational points of this branch, avoiding the finitely many zeros of \eqref{hsq}. As $t\to+\infty$,
$f_+(t)=t+1+o(1)$, so the two coordinates can be arbitrarily large simultaneously. The involution
$(t,f)\mapsto(-f,-t)$ exchanges $a,b$ and preserves $c$, giving the corresponding assertions for $f$.

This proves the remaining density assertion, which concerns projections to single coordinates.
\end{proof}

\subsection*{Positive sides} If $a,b,c$ themselves must be positive, the directly admissible region lies
in $(-1,1)^2$ \cite[Proposition~3.3]{Wang}. The interval is sharp for each projection. For $-1<t<1$ the
left side of \eqref{c4} has values $1-t^2>0$ and $(t-1)(t+3)<0$ at $f=-1,1$. Its unique root in $(-1,1)$
varies continuously through $(0,-1/2)$. On this arc the only zeros of $H$ are $(0,-1/2)$ and $(1/2,0)$,
at both of which all three entries of \eqref{sides} are positive. No entry can vanish elsewhere since
$H>0$. The same density argument applies to this arc. In particular, for $1/2<t<1$ the interior root is
positive and tends to $1$ as $t\to1$. Both coordinates can thus approach $1$ from below even with
positive parameters and positive sides.

\section{The third median on every rational section}
Fix $t\in\Q\setminus\{0,1,-1\}$ and put
\[
 Q_t(f)=2a^2+2b^2-c^2=\sum_{j=0}^4 q_j f^j.
\]
Let $C_t$ be the smooth projective model of $z^2=Q_t(f)$. The curve and its elliptic model appear in
\cite{Buchholz,DP}. Buchholz \cite[Section 4]{Buchholz} discusses positive rank on each fibre. The
generic rank over $\Q(t)$ is three \cite{DP}. Here is a short independent verification of positivity at
every specialization using the coefficient relation.

\begin{proposition}\label{median}
For every $t\in\Q\setminus\{0,1,-1\}$, the curve $C_t$ has a rational point and positive rational rank.
\end{proposition}
\begin{proof}
Put $k=3t+1$ and $h=2(t+1)(3t^2-t+2)$. We have $q_4=k^2$ and $q_0=(t-2)^2(t+1)^2$. The binary quartic discriminant is
\[
 12^6 t^4(t^2-1)^4(t^4+34t^2+1)(9t^4-14t^2+9),
\]
which is nonzero. In particular, $C_t$ has genus one. The substitutions
\[
 x=2kz+2k^2f^2+q_3f-h,\qquad
 y=(4k^2f+q_3)z+kQ'_t(f)
\]
give the equation of \cite[(2)]{DP},
\[
 y^2=x\bigl(x^2+9(1+t^2)^2x-576t^2(t^2-1)^2\bigr).
\]
For $k\ne0$, recover $f$ by the linear identity
\[
 2ky=(4k^2f+q_3)(x+h)+(4k^2q_2-q_3^2)f+2k^2q_1
\]
and then recover $z$. For $k=0$ the formulas reduce to $x=q_3f-h$, $y=q_3z$ with $q_3=32/3$. Thus the
smooth projective curves are isomorphic.

Take $A,B,g,U,D$ as in \eqref{coeff}. Scaling $x$ by $B^4/g^2$ and $y$ by $B^6/g^3$ gives an integral
model, using $U^2-D^2=4AB(A^2-B^2)/g^2$. We get
\begin{equation}\label{scaled}
 Y^2=X\bigl(X^2+9D^2 X-36(U^2-D^2)^2\bigr).
\end{equation}
By substitution it contains
\[
 P=\left(-\frac{144U^2}{25},\
           \frac{72U(25D^2-7U^2)}{125}\right).
\]
We have $5\nmid U$. Indeed, otherwise $(A+B)^2\equiv 2B^2\bmod 5$, impossible by coprimality and the
fact that $2$ is a nonsquare modulo $5$. Thus $v_5(X(P))=-2$. The translation $X'=X+3D^2$ gives an
integral short Weierstrass equation and preserves this negative valuation. Nagell--Lutz \cite[Theorem
18.5]{Stoll} shows that $P$ has infinite order.
\end{proof}

\section{What finitely many local tests can detect}
\begin{theorem}\label{locals}
Fix $t\in\Q\setminus\{0,1,-1\}$. Let $S$ be a finite set of primes and choose any
$\eta_p\in\Q_p^\times/\Q_p^{\times2}$ for each $p\in S$. Infinitely many $f\in\Q$ satisfy
\[
 H(t,f)>0,\qquad Q_t(f)\in\Q^{\times2},\qquad
 [H(t,f)]_p=\eta_p\quad(p\in S).
\]
In particular all three medians can be rational while the area passes every test in $S$ and is irrational over $\Q$.
\end{theorem}
\begin{proof}
There is a rational point $R$ on $C_t$ at which $H(t,f)$ has a simple zero. For $t\notin\{2,1/2\}$ take
$f_0=0$, where $Q_t(0)=(t-2)^2(t+1)^2\ne0$. For $t=2,1/2$ take $f_0=1$, where $Q_t(1)=4t^2(t-3)^2\ne0$.
In each case just one of the eight area factors vanishes. Choose either sign of the square root. Since
$z(R)\ne0$, the projection to $f$ is unramified there. Thus $H(t,f)$ is a local parameter at $R$.

Use $R$ as the origin of $C_t$ and take a point of infinite order by Proposition~\ref{median}. Replace
it by a common nonzero multiple $P$ lying in the real identity component and in a sufficiently small
open subgroup at each $p\in S$. Such subgroups have finite index by compactness. The formal logarithm
identifies the latter subgroups with additive balls in $\Q_p$ \cite[Chs.~IV, VII]{Silverman}. This holds
also at $2$ and at primes of bad reduction on taking the subgroup small enough.

For a fixed $p$ the map $n\mapsto nP$ extends from $\Z$ to $\Z_p$ by the logarithm. Its image contains a
neighborhood of $R$ because $\log(P)\ne0$. The local inverse function theorem now shows that the values
of $H$ on this image contain a neighborhood of zero. Every square class contains arbitrarily small
nonzero elements. It is open away from zero. Consequently some congruence $n\equiv n_p\bmod p^{k_p}$
guarantees the required nonzero class.

The Chinese remainder theorem combines these conditions into one progression $n=n_0+Mj$. On the real
identity component, a circle, $MP$ still has infinite order. Consequently the points $nP$ in this
progression are dense on that circle. Near $R$ the function $H$ changes sign. Choose a small open arc on
the positive side with finite $f$ and $z\ne0$. Infinitely many of the points lie on it. The degree-two
projection gives infinitely many distinct $f$.

Finally take all prescribed classes to be squares and prescribe a nonsquare at one additional prime
outside the original $S$. The area cannot then be rational.
\end{proof}

\smallskip\noindent\emph{Failure at infinitely many primes.}
Fix such an $f$ and put $d=\sfree(H(t,f))>1$. Let $T$ be any finite set of primes containing $S$
and all prime factors of $2d$. If an odd prime $r$ divides $d$, choose $u>0$ by the Chinese remainder
theorem with $u\equiv1\pmod8$, a nonsquare modulo $r$ and $1$ modulo all other odd primes in $T$.
For $d=2$ take $u\equiv5\pmod8$ and $u\equiv1$ modulo all odd primes in $T$.
Quadratic reciprocity and its supplement at $2$ give the Jacobi symbol $(d/u)=-1$.
Some prime $\ell\mid u$ thus satisfies $(d/\ell)=-1$, so $H(t,f)$ is a nonsquare in $\Q_\ell$.
Since $\ell\notin T$ and $T$ was arbitrary, this same $f$ fails the test at infinitely many primes.

\subsection*{A numerical example on an empty section}
Take $t=2/3$ and $f=-1853/1469$. After scaling, the signed sides and the absolute doubled medians are respectively
\[
 (-15\,011\,474,16\,469\,357,6\,413\,019),\qquad
 (19\,984\,712,16\,177\,225,30\,855\,167).
\]
For the Heron polynomial $H_*$ of these primitive sides, the pairs of valuation and reduced unit at
$2,3,5,11$ are $(14,1),(2,1),(2,1),(2,5)$, with units reduced modulo $8$ at $2$ and modulo $p$
otherwise. Thus all four local tests pass. But $F_6=6m+5n=-3773=-7^3\cdot11$ is the unique factor
divisible by $7$. In fact $v_7(H_*)=3$. The global support argument in Section~\ref{classes} already
eliminates the point without having to impose a separate test at every good prime.

\section{Counting all second coordinates}\label{counting}
We return to $N(t)$, which counts all rational values of $f$ with nonzero square Heron product. For a
reduced pair $(A,B)$ set
\begin{equation}\label{delta}
\Delta(A,B)=6\prod_{\ell_i(A,B)\ne0}|\ell_i(A,B)|,
\end{equation}
with the eight linear forms of \eqref{ell}. Let $\omega(u)$ count the distinct prime divisors of a positive integer $u$.
\begin{theorem}\label{allpoints}
There are absolute constants $L>1$ and $b>0$ such that for every rational $t=A/B$ we have
\begin{equation}\label{fiber}
N(t)\le L^{1+\omega(\Delta(A,B))}.
\end{equation}
For all $X\ge2$ we have
\begin{equation}\label{total}
\sum_{\mathrm{ht}(t)\le X}N(t)\ll X^2(\log(2X))^b,\qquad \sum_{1\le |k|\le X}N(1/(3k))\ll X(\log(2X))^b.
\end{equation}
In particular, for every $\epsilon>0$ we have $N(1/(3k))\ll_\epsilon |k|^\epsilon$ for all nonzero integers $k$.
\end{theorem}
\begin{proof}
At $t=0,1,-1$ the Heron product vanishes identically. In all other cases consider the double cover of
the projective line defined by \eqref{heron}, removing square factors. Each nondegenerate solution gives
a rational point on the smooth projective model $Y_t$. Distinct second coordinates give distinct points.

The determinants in \eqref{forms} have no prime divisors outside those of \eqref{delta} whenever they
are nonzero. Indeed, their nonconstant factors are among the $\ell_i$ and their numerical factors have
prime divisors only $2,3$. Buchholz \cite[Section~4.7, pp.~65--66]{Thesis} treats the degree
drop at $t=1/3$ on p.~65 and lists $1/2,-3,-2$ in cases (i)--(iii) on p.~66.
For $t\notin\{0,1,-1\}$ the determinant table gives the following complete list of
proportional pairs $F_i,F_j$. The first collision is at infinity and the other three are finite.
\begin{equation*}
(t,\{i,j\})=(1/3,\{0,4\}),\ (1/2,\{1,7\}),\ (-3,\{2,6\}),\ (-2,\{3,5\}).
\end{equation*}
At each exception remove the repeated pair, absorbing its
scalar into $C$. In the displayed order the multipliers $F_j/F_i$ are $4,2,2,1$. Thus the number of
simple rational branch points is eight or six, giving genus $g=3$ or $2$ by Riemann--Hurwitz.

Put $S=\{p:p\mid\Delta(A,B)\}$. Move a remaining rational branch to infinity by an integral unimodular
change of variables, using a primitive coefficient row. The content of that row has prime divisors only
in $S$, since it divides each nonzero determinant with that row. Dehomogenization gives
\begin{equation*}
y^2=c\prod_{\nu=1}^{2g+1}(a_\nu x+b_\nu)=u\prod_{\nu=1}^{2g+1}(x-r_\nu),
\end{equation*}
where $u=c\prod_\nu a_\nu$ is an integer. The leading coefficients $a_\nu$ have prime divisors only in
$S$ by taking determinants with the row at infinity. The same holds for $c$. Setting $X'=ux$, $Y'=u^g y$
gives a monic model with integral roots $u r_\nu$. Their differences are nonzero integers with prime
divisors only in $S$, by the determinant formula.

Let $J_t$ be the Jacobian of $Y_t$ and $\rho$ its rank over $\Q$. For this split odd-degree model,
complete $2$-descent embeds $J_t(\Q)/2J_t(\Q)$ in tuples of $2g+1$ rational square classes whose product
is trivial and whose support lies in $S$ \cite[Section~5]{Hyp}. Each coordinate has at most $1+|S|$
independent bits, one for the sign and the rest for prime exponents modulo two. The last coordinate is
determined. All $2g$ dimensions of two-torsion are rational, so
\begin{equation*}
\rho+2g\le 2g(1+|S|),\qquad \rho\le 2g|S|.
\end{equation*}
By the uniform Mordell bound of Dimitrov, Gao and Habegger \cite[Theorem~1.1]{DGH}, $\#Y_t(\Q)\le
c_g^{1+\rho}$ for a constant depending only on $g$ over $\Q$. Taking $L=\max(2,c_2,c_3)^6$ proves
\eqref{fiber}.

To sum the estimate, set $w(n)=L^{\omega(|n|)}$ for $n\ne0$ and $w(0)=1$. The right side of
\eqref{fiber} is at most $L^3\prod_i w(\ell_i)$. Choose an integer $r\ge L^8$ and write $\tau_r(n)$ for
the number of ordered factorizations of $n$ into $r$ positive integers. Allocating each prime power to
one factor shows that $w(n)^8\le\tau_r(n)$ for positive $n$. Summing over the first $r-1$ factors yields
\begin{equation*}
\sum_{1\le n\le Z}\tau_r(n)\le Z(1+\log Z)^{r-1}.
\end{equation*}
On $|A|,B\le X$, $B>0$, each value of any one form occurs $O(X)$ times and has absolute value at most
$4X$. Applying H\"older's inequality to the eight factors gives the first bound of \eqref{total} with
$b=r-1$. On $(A,B)=(1,3k)$ the first form is constant and each of the others takes any value at most
once. The same argument gives the second bound, since changing both signs leaves \eqref{delta}
unchanged.

Finally $\Delta(1,3k)\ll |k|^7$. For every $\eta>0$ the inequality $L^{\omega(n)}\ll_\eta n^\eta$
follows by treating the finitely many primes with $p^\eta<L$ separately. Choose $\eta=\epsilon/7$.
\end{proof}

In particular the proportion of rational-area pairs among all pairs of height at most $X$ in each
coordinate tends to zero, since there are of order $X^4$ such pairs. This is compatible with
Theorem~\ref{main}. The bounds count second coordinates and do not bound their individual heights.

\section{The product of two coefficient denominators}
Write $\odd(n)=n/2^{v_2(n)}$ for positive integers $n$. For primitive positive integral sides $(a,b,c)$
let $L$ be the doubled median to $b$ and assume it is rational, hence integral. Put $N=a^2+c^2$. The two
coefficient pairs satisfying $ua+vc=-b$ and $u^2+v^2=2$ are
\[
 (u_\pm,v_\pm)=W_\pm/N,\qquad
 W_\pm=(-ab\pm cL,-bc\mp aL).
\]
Indeed $L^2=2N-b^2$. Let $D_\pm$ denote the least common denominators of these pairs. They are
coefficient denominators in \eqref{coeff} by the inverse formula of Section~\ref{orbits}. For a perfect
shape both are realized by parameters using \eqref{roots}.

\begin{lemma}\label{product}
One has $D_+D_-=\odd(a^2+c^2)$.
\end{lemma}
\begin{proof}
Let $g_\pm$ be the positive gcd of the two entries of $W_\pm$. Since their squared norm is $2N^2$, we
have $g_\pm^2\mid 2N^2$ and $g_\pm\mid N$. Hence $D_\pm=N/g_\pm$. The four products of one entry of
$W_+$ and one entry of $W_-$, divided by $N$, are
\[
 b^2-2c^2,\quad b^2-2a^2,\quad 2ac+bL,\quad 2ac-bL .
\]
An odd prime dividing all four would divide $ac$ and then $a,b,c$, which is impossible. Taking the gcd
of the original four products gives $\odd(g_+g_-)=\odd(N)$. Both denominators are odd, proving the
identity.
\end{proof}

For a perfect shape this gives $\odd(a^2+c^2)\ge401^2=160801$ for every pair of sides. The converse does
not follow from the product alone, since a large product does not force its smaller factor to be large.

\begin{remark}[Counting primitive shapes]\label{count}
Let $P(T)$ count perfect shapes whose primitive representative has longest side at most $T$,
where $T\ge1$. With $D_\OO$ denoting the common denominator of an orbit, we have
\[
 2P(T)\le\sum_{401\le D_\OO\le T}\min_{t\in\OO}N(t)
 \ \le\ \tfrac18\sum_{401\le D(t)\le T}N(t)
 \ \ll T(\log(2T))^{b}.
\]
Here $b$ is the exponent in Theorem~\ref{allpoints}. It depends on the constants in the
uniform Mordell bound \cite{DGH}, and our argument gives no numerical value for it.

A primitive representative of a perfect shape has exactly two odd sides. Three odd sides would give
$H\equiv3\pmod4$. With a single odd side, the square of the doubled median to it would be $7$ modulo
$8$. Label the two odd sides $a,c$. Then
\[
 401\le\min(D_+,D_-)\le\sqrt{(a^2+c^2)/2}\le T .
\]
Assign the triangle to one orbit attaining this minimum, breaking ties arbitrarily. By
Lemma~\ref{propagation} each assigned shape accounts for two distinct parameters on every section of
that orbit. A parameter pair determines just one primitive shape, so summing proves the first
inequality. The minimum is at most the mean. The last estimate follows from $\htq(t)\le\sqrt{2T}$ and
Theorem~\ref{allpoints}.
\end{remark}

\section{Computational methods, reproducibility and scope}\label{certs}
The proofs use finite computations with exact integers and rational numbers. The supplementary
directory \texttt{anc/} contains five Python programs, instructions and
expected outputs. The programs include all inputs and require only the Python standard library
(Python 3.10 or later). The files are archived on Zenodo (version~2.0.0)~\cite{WangCode}.
\begin{itemize}
\item \texttt{verify\_D.py} enumerates the orbits by primitive sums of two squares and checks the
enumeration by height. It verifies the five witnesses and recomputes all the local and cubic
calculations for Theorem~\ref{bound}. It writes \texttt{sections.csv} and \texttt{covers.csv}, including
each twist, the scaled roots, the matrix dimensions and the good reduction counts.
\item \texttt{verify\_uniform.py} checks the polynomial identities, the lists of Lemma~\ref{sieve}, the
$32$ covers in Table~\ref{covers} and both possible patterns of quadratic characters. Its computations
at the reference pairs apply to the whole families by Sections~\ref{families} and \ref{descent}.
\item \texttt{check\_medians.py} imports the rational arithmetic of \texttt{verify\_D.py} and verifies
the identities for the third median and the example following Theorem~\ref{locals}.
\item \texttt{verify\_prime.py} and \texttt{verify\_reciprocal\_band.py} verify the coefficient bounds
and the finite residue calculations in the two appendices.
\end{itemize}
\noindent\textit{Development of the calculations.}
Discussions with ChatGPT (GPT-6.3, OpenAI) and Claude Opus 5.5 (Anthropic) led me to organize the
exclusions by $D$ and to test the sections $t=1/3$ and $t=2/3$. Claude helped generalize
the section calculation, select representatives and implement the initial computation for
$D\le100$. ChatGPT wrote all five programs listed above. Neither tool is needed to run them.

\smallskip
\noindent
The certificates for empty sections place no bound on the other coordinate. In contrast,
Theorem~\ref{prime} gives a lower bound for its denominator, and Proposition~\ref{strip} restricts both
parameters. The question of existence of a perfect shape outside the excluded orbits remains open.

\appendix

\section{Reciprocal parameters}\label{recip}

For $t=1/q$ with $q=3k$ and $k$ a positive integer, the prime conditions of Theorem~\ref{uniform} are
unavailable. For $k=5$, the example in \cite[Table~4.5, p.~64]{Thesis} gives
\begin{equation*}
(t,f)=(1/15,24/25),\qquad (a,b,c)=\frac{112}{28125}(51,73,26).
\end{equation*}
The primitive triangle has semiperimeter $75$, area $420$ and doubled medians $97,35,4\sqrt{949}$. Thus
this is an area point, but its third median is irrational.

There is an elementary distinction between this example and the particular curve \eqref{c4}. If $t=1/q$
on \eqref{c4} with integral $|q|\ge3$, its discriminant in $f$ would make
\begin{equation*}
[2q(q-1)]^2+(q+1)^2
\end{equation*}
a square. It lies strictly between the square of $2q(q-1)$ and the next square, the upper gap being
$3q(q-2)>0$. Hence this curve alone misses all such reciprocal sections.
\begin{theorem}\label{prime}
Let $p$ be any prime, $q=3p$, and $t=1/q$. If $0<f=m/n<1$ is reduced and produces a perfect triangle, then $n>q$.
\end{theorem}
\begin{proof}
The signs in \eqref{heron} give $1-2/q<f<1$. Thus $0<n-m<2n/q$. If $n\le q$, necessarily $m=n-1$ and
$q/2<n\le q$. For $p=2,3$ the resulting list is checked directly.

Use the original forms in \eqref{forms} before removing contents. For $p\ge5$, the constant $C=q(q^2-1)$
has $p$-adic valuation one. Since some $F_i$ must vanish modulo $p$, \eqref{forms} gives
\begin{equation*}
p\mid n(n-1)(2n-1)(4n-3).
\end{equation*}
In fact the last four factors in \eqref{forms} reduce to $4n-3,-n,n,2n$ modulo $p$. Consequently
$4n=hp+b$ with $b\in\{0,2,3,4\}$. The inequalities $6p<hp+b\le12p$ and integrality of $n$ leave the
eight pairs of Table~\ref{cut}.

For a fixed pair $(h,b)$ introduce an indeterminate $x$, let $q=3x$, $N'=hx+b$ and $m'=N'-4$. Multiply
the sides \eqref{sides} at $(1/q,m'/N')$ by $q^2(N')^2$ to obtain integer polynomials $a_*,b_*,c_*$.
They have degree at most three since $m'-N'$ is constant. The polynomial
\begin{equation*}
P_*(x)=2a_*^2+2b_*^2-c_*^2
\end{equation*}
must take an integer square value at $x=p$. In each row its degree is six and its leading coefficient is
a positive square. Matching powers $x^6,x^5,x^4,x^3$ determines a cubic $R=\sum_{i=0}^3r_ix^i$ with
$r_3>0$ and $E=P_*-R^2=\sum_{i=0}^2e_ix^i$. Let $K$ clear the denominators of $R$.
\begin{table}[htbp]
\centering\small
\caption{Clearing denominators and exclusive upper bounds for the eight cases.}\label{cut}
\begin{tabular}{@{}cccccccc@{}}
\toprule
$h$ & $b$ & $K$ & $X_0$ & $h$ & $b$ & $K$ & $X_0$ \\
\midrule
8 & 0 & 453789 & 765606 & 7 & 3 & 70174377 & 284002657 \\
12 & 0 & 2187 & 4756 & 9 & 3 & 84375 & 413637 \\
6 & 2 & 1 & 1000 & 11 & 3 & 421697529 & 2792273956 \\
10 & 2 & 17280 & 21726 & 8 & 4 & 453789 & 4962714 \\
\bottomrule
\end{tabular}
\end{table}

For $T=1000$ put
\begin{equation*}
L=r_3-\sum_{i<3}|r_i|T^{i-3},\qquad U=\sum_{i=0}^2|e_i|T^{i-2}.
\end{equation*}
The certificate checks $L>0$ and $2|e_2|>U$. Thus for $x\ge T$ we have $R(x)\ge Lx^3$ and $0<|E(x)|\le
Ux^2$. For $x\ge X_0=\max(T,\lfloor KU/L\rfloor+1)$ a square $P_*(x)=Y^2$ with $Y\ge0$ would imply
\begin{equation*}
0<|Y-R(x)|=\frac{|E(x)|}{Y+R(x)}\le\frac{U}{Lx}<\frac1K,
\end{equation*}
which is impossible at an integer $x$. Below each cutoff the program enumerates the permitted residues
of odd $x$ modulo $4$, imposing square residues for the Heron product and $P_*$ at successive primes.
All surviving integers are tested by exact integer square roots. No simultaneous solution remains. Only
six integers reach the final square tests, two in the row $(7,3)$ and four in $(11,3)$. This proves the
theorem for all primes $p$.
\end{proof}

\subsection*{An area bound for almost all prime indices} There is also an asymptotic obstruction using
the area equation alone. For a nonzero integer $u$ let $s(u)$ be the product of the odd primes occurring
to odd exponent in $u$. Put $q=3p$ with $p\ge5$ prime and $S=\min(s(q-1),s(q+1))$.
\begin{proposition}\label{lower}
If $0<f=m/n<1$ in lowest terms and $H(1/q,f)$ is a nonzero square, then $n>(q/32)S^{1/5}$.
\end{proposition}
\begin{proof}
Write $a=n-m$, so $0<a<2n/q$. If $p\mid a$, the result follows from $n>pq/2$ and $S\le q+1$. Otherwise
the argument modulo $p$ above gives $4n=hp+ba$ with $b\in\{0,2,3,4\}$, $0<h\le12n/q$. Put $w=b/4$ and
$x=h/(12a)$. Thus $n/a=xq+w$.

For $\sigma=\pm1$ put $\Lambda_1=\{-1,0,1/2,1\}$ and $\Lambda_{-1}=\{-1/2,0,1/2,1\}$. Every prime
dividing $s(q-\sigma)$ is at least $5$ and occurs to odd order in $C$. Reducing \eqref{forms} at
$q=\sigma$ shows that one of $a$ or $n-\lambda a$ for $\lambda\in\Lambda_\sigma$ must vanish modulo that
prime. Hence
\begin{equation*}
s(q-\sigma)\ \mid\ a\prod_{\lambda\in\Lambda_\sigma}\bigl(\sigma h+3(b-4\lambda)a\bigr).
\end{equation*}
If either product is nonzero, its absolute value is less than $2\cdot60^4(n/q)^5$, which proves the
bound. If both vanish, $w+x\in\Lambda_1$ and $w-x\in\Lambda_{-1}$. Here $x>1/2-w/q$ and $q\ge15$. If
$w=0$ the only possible $x$ in the two sets is $1/2$, violating the strict inequality. For $w=3/4$ or
$1$ the first set forces $x\le1/4$. Thus $w=1/2$ and $x=1/2$. Then $f=(1-t)/(1+t)$ at $t=1/q$, and
\begin{equation*}
H(t,f)=\left(\frac{16t^3(1-t)}{(1+t)^3}\right)^2(9-t^2)(3+t^2).
\end{equation*}
This would require $(9q^2-1)(3q^2+1)$ to be a square, which is impossible modulo $3$.
\end{proof}

For any $\epsilon>0$, outside a set of primes of relative density zero this implies $n>q^{6/5-\epsilon}$
for all sufficiently large $p$. Indeed, the number of positive $u\le X$ with $s(u)\le X^{1-\eta}$ is
$O(X^{1-\eta/2})$ for $0<\eta<1$, by writing $u=dv^2$ or $2dv^2$ and summing over $d\le X^{1-\eta}$.
Apply this to $3p\pm1$, take $0<\eta<\min(1,5\epsilon)$ and use the prime number theorem.

\section{A band of reciprocal pairs}\label{band}

\begin{proposition}\label{strip}
For integers $q,l\ge3$, take $(t,f)=(1/q,-1/l)$, $s=q+l$ and $d=|q-l|$. Rational area is impossible if
$s\ge32\max(5,d)^8$. In the full band $d\le12$ the only rational-area pairs are $(q,l)=(3,15),(15,3)$.
Neither gives a perfect triangle.
\end{proposition}
\begin{proof}
Let $J=d^2$ and $a=s^2-J$. Direct expansion gives $H=16W/(ql)^8$ with $W$ integral and
\begin{equation*}
128^2W=a\big((a+4)^2-16s^2\big)(a+4s-12)(a+4s)\big((a-2s)^2-36J\big).
\end{equation*}
Write $P=128^2 W$ and choose the monic degree-seven polynomial $B$ in $s$ for which $R=P-B^2$ has degree
at most six in $s$. Successively matching the coefficients from $s^{13}$ down to $s^7$ gives
$16B\in\Z[s,J]$. The leading coefficient $C=[s^6]R$ satisfies
\begin{equation*}
64C=35J^4-912J^3-28896J^2+75520J-1596672.
\end{equation*}
One has $|C|>1$ by checking $d\le6$ and grouping the first three terms for $J\ge49$. For each pair
$(F,h)$ in the following display the sum $\sum_{i,j}|F_{ij}|5^{2j+8(i-h)}$, where $F_{ij}=[s^iJ^j]F$, is
bounded respectively by
\begin{equation*}
(B-s^7,7),\quad(R,7),\quad(R-Cs^6,6)\qquad\longmapsto\qquad 1/1000,\quad2,\quad7.
\end{equation*}
These finite coefficient checks are in the certificate. Each term satisfies $i<h$ and $2j\le8(h-i)$. For
$s\ge32\max(5,d)^8$ it follows that $|F|/s^h$ is at most the indicated bound divided by $32$. Therefore
$B>0.999s^7$, $R\ne0$, $|R|<s^7/16$ and $\sqrt P+B>s^7$. A square $W$ would force $0<|\sqrt P-B|<1/16$,
a contradiction.

For $d\le12$ the sharper coefficient sums at $s=10^5$ give $B>0.9s^7$ and $0<|R|<1.1|C|s^6$ for all
larger $s$. The gap between $B$ and an unequal integral $\sqrt P=128\sqrt W$ is at least $g=1/16$,
improved to $8$ for even $d$ since then $s$ is even and $8\mid B$. Thus it suffices to test
$s<\max(10^5,\lceil2|C|/g\rceil)$. The largest cutoff is $2\,735\,686\,058$ at $d=11$. For each $d$
write $l=q+d$ by symmetry. For a modulus $m$ the program records the residues of $q$ for which
$W(q,q+d)$ is a square modulo $m$, allowing zero. It repeats the resulting periodic masks over the
integer interval $3\le q\le\lfloor(\text{cutoff}-d-1)/2\rfloor$ and intersects them. Exact square tests
on the surviving integers give only $(3,15)$ in this order. The reduced sides in both orders are
$51,73,26$ up to permutation of the first two.
\end{proof}

\bigskip
\noindent\textit{Acknowledgements.} I thank Professor Manabu Ozaki for his guidance and advice.

\smallskip
\noindent\textit{Funding.} This research received no specific funding.

\noindent\textit{Declaration of competing interest.} I declare no competing interests.

\section*{Author contributions}
\enlargethispage{\baselineskip}
I formulated the research questions and directed the investigation. I proposed extending
my $2$-adic analysis \cite{Wang} to arbitrary primes to exclude entire families of parameters.
I also proposed studying $t=1/(3k)$, especially for prime $k$ (Appendix~\ref{recip}). My question
about combining a rational third median with local area tests led to Theorem~\ref{locals}.

I have completed a thorough review of all mathematical statements, proofs, computations
and verification programs presented in this paper.

\section*{Declaration of generative AI and AI-assisted technologies in the manuscript preparation process}
I used ChatGPT (OpenAI) and Claude (Anthropic) to explore proof strategies.
Section~\ref{certs} details their roles in the research and programming.
ChatGPT drafted most of the proofs of Theorems~\ref{bound}, \ref{main}, \ref{uniform},
\ref{locals} and~\ref{allpoints}, including the descent and the sieve for repeated norms,
and assisted with editorial revisions. I have carefully reviewed and evaluated the
mathematical arguments and computational results, and I take full responsibility for
the accuracy and integrity of this paper.

\end{document}